\documentclass[a4paper,11pt,reqno]{amsart}
\usepackage[T1]{fontenc}
\usepackage{lmodern}
\usepackage{amssymb}
\usepackage[hmargin=29mm,top=28mm,bottom=28mm,headheight=14pt,headsep=6mm]{geometry}
\usepackage{microtype}
\usepackage[hidelinks,bookmarksnumbered=true]{hyperref}
\hypersetup{
  pdftitle={Centres of balls in the Gromov-Hausdorff class. Uniqueness and stabilization},
  pdfauthor={E. K. Zagidulin},
  pdfsubject={Metric geometry},
  pdfkeywords={Gromov-Hausdorff distance, centre of a ball, equilateral space, density},
  pdflang={en-GB}
}
\newcommand{\doi}[1]{\href{https://doi.org/#1}{\mbox{DOI~#1}}}
\newcommand{\arxiv}[1]{\href{https://arxiv.org/abs/#1}{\mbox{arXiv:#1}}}
\newcommand{\GH}{\mathcal{GH}}
\newcommand{\dgh}{d_{\mathrm{GH}}}
\newcommand{\B}{\overline{B}}
\newcommand{\Cen}{\mathcal{C}}
\newcommand{\Rels}{\mathcal{R}}
\newcommand{\eps}{\varepsilon}
\newcommand{\pre}{\preccurlyeq}
\DeclareMathOperator{\diam}{diam}
\DeclareMathOperator{\dis}{dis}
\DeclareMathOperator{\dens}{dens}
\DeclareMathOperator{\dist}{dist}
\DeclareMathOperator{\Cent}{Cent}
\newtheorem{theorem}{Theorem}
\newtheorem{prop}{Proposition}
\newtheorem{lemma}{Lemma}
\newtheorem{cor}{Corollary}
\theoremstyle{definition}
\newtheorem{example}{Example}
\theoremstyle{remark}
\newtheorem*{remark}{Remark}
\title[Centres of balls in the Gromov--Hausdorff class]%
{Centres of balls in the Gromov--Hausdorff class\\[3pt]
 Uniqueness and stabilization}
\author{E. K. Zagidulin}
\date{}
\keywords{Gromov--Hausdorff distance, centre of a ball, equilateral space,
nonexpansive map, density}

\begin{document}
\begin{abstract}
We study closed balls of finite radius in the class of all nonempty metric
spaces equipped with the Gromov--Hausdorff distance. Every ball determines
its radius. If $s\ge r$, every centre of $\overline{B}_r(X)$ is also a
centre of $\overline{B}_s(X)$. If $X$ has finite diameter $D$, the class
of centres is constant for $r\ge D/2$. If $X$ has infinite density
$\kappa$, the number of centres up to zero Gromov--Hausdorff distance
is at most $2^\kappa$. For a ball with a compact centre $K$,
the centres are precisely the dense subspaces of $K$ up to isometry.
For an infinite equilateral space with $\kappa$ points and side length $a$,
the centre is unique up to isometry for $r<a/2$. For $r\ge a/2$ we
characterize all centres in terms of partitions and construct $2^\kappa$
complete centres at pairwise Gromov--Hausdorff distance $a/4$.
For any prescribed diameter $D>0$ and radius $0<t\le D/2$, we construct
a complete space of diameter $D$ for which loss of uniqueness and
stabilization both occur at radius $t$.

\end{abstract}
\maketitle

\section{Introduction}\label{sec:intro}

To what extent does a closed ball determine its centre and radius?
In Gromov--Hausdorff geometry this question has two distinct aspects.
First, nonisometric spaces can be at zero Gromov--Hausdorff distance.
For example, a space and its completion determine the same balls at
every radius. Second, even two complete spaces at positive distance
from each other can determine the same ball. We ask at which radii
this second phenomenon occurs.

Let \(\GH\) denote the class of all nonempty metric spaces up to isometry.
The Gromov--Hausdorff distance \(\dgh\) is an extended pseudometric on
\(\GH\) and may take the value \(+\infty\). All radii in this paper are
finite and nonnegative. Write
\[
  \B_r(X)=\{Z\in\GH\mid \dgh(X,Z)\le r\}.
\]
We call \(Y\) a \emph{centre} of a ball \(B\) if \(B=\B_s(Y)\) for some
\(s\). Proposition~\ref{pr:radius} shows that \(\B_r(X)=\B_s(Y)\) always
implies \(r=s\). Thus it suffices to study the class
\begin{equation}\label{eq:centres}
 \Cen_r(X)=\{Y\in\GH\mid \B_r(Y)=\B_r(X)\}.
\end{equation}
We write \(X\cong Y\) if \(X\) and \(Y\) are isometric, and \(X\sim_0Y\)
if \(\dgh(X,Y)=0\). We denote the collection of equivalence classes
of \(\Cen_r(X)\) under \(\sim_0\) by \(\Cent_r(X)\).
In Section~\ref{ss:density} we show that, for each fixed ball, one can
choose a set of representatives of these classes.

For background on the Gromov--Hausdorff distance, see~\cite{bbi}.
Borzov, Ivanov and Tuzhilin~\cite{bit} proved that this distance is
intrinsic on the entire class \(\GH\).
Grigor'ev, Ivanov and Tuzhilin~\cite{git} expressed the distance to an
equilateral space in terms of invariants of partitions. We show that
one of their invariants, together with the diameter and density,
determines whether a space is a centre of a given ball about an
equilateral space at large radii.

Our proofs rely on a one-sided estimate for correspondences that follows
from inclusion of balls. For compact spaces, the estimate with arbitrarily
small error is equivalent to the existence of a nonexpansive surjection.
 For general metric spaces it is essential to allow
arbitrarily small errors, since an exact nonexpansive surjection may fail
to exist (Example~\ref{ex:sup}).

In Section~\ref{sec:general} we prove monotonicity in the radius, stabilization
by half the diameter, and a bound on the number of classes of centres in
terms of density (Theorems~\ref{th:stable} and~\ref{th:density}).
In Section~\ref{sec:compact} we prove uniqueness of a compact centre
and deduce a description of all centres of the same ball.
Section~\ref{sec:simplex} shows that infinite equilateral spaces attain
both bounds. In Section~\ref{sec:threshold} we adjoin a single point
to an equilateral space to prescribe the diameter and the threshold
for loss of uniqueness independently, subject to the bound above.

\section{Comparison of balls and stabilization of centres}\label{sec:general}

\subsection{Correspondences and the radius of a ball}

A \emph{correspondence} between \(X\) and \(Y\) is a relation
\(R\subseteq X\times Y\) whose two coordinate projections are surjective.
Write \(\Rels(X,Y)\) for the set of all such relations. For arbitrary
metric spaces, the correspondence formula~\cite[Theorem~1]{bit} gives
\begin{equation}\label{eq:gh}
  2\dgh(X,Y)=\inf_{R\in\Rels(X,Y)}\dis R,\qquad
  \dis R=\sup_{(x,y),(x',y')\in R}
  |d_X(x,x')-d_Y(y,y')|.
\end{equation}
The quantity \(\dis R\) is the \emph{distortion} of \(R\).
In particular, if \(\dgh(X,Y)\le r\), then for every \(\eps>0\) there is
a correspondence of distortion less than \(2r+\eps\). We do not assume
that the infimum in~\eqref{eq:gh} is attained.

If \(A\) is dense in \(X\), then \(\dgh(A,X)=0\). Indeed, all pairs
\((u,x)\in A\times X\) with \(d_X(u,x)<\eps\) form a correspondence
of distortion at most \(2\eps\). By the triangle inequality, replacing a
centre by a space at zero distance from it preserves all its balls.

\begin{prop}\label{pr:radius}
For all \(U,V\in\GH\), the inclusion \(\B_r(U)\subseteq\B_s(V)\)
implies \(r\le s\). In particular, equal balls have equal radii.
\end{prop}
\begin{proof}
The assertion is immediate for \(r=0\). Suppose \(r>0\).
Take a set \(F\) of cardinality strictly greater than \(|V|\), and
put the distance between any two distinct points of \(F\) equal to \(2r\).
Equip \(W=U\times F\) with the maximum metric. The graph of the projection
\(W\to U\) has distortion at most \(2r\), so \(W\in\B_r(U)\).

Fix \(u_0\in U\). In any correspondence between \(W\) and \(V\), two
distinct points of the fibre \(\{u_0\}\times F\) must have a common
partner in \(V\). Otherwise, choosing one partner for each point of the
fibre would give an injection \(F\to V\). Thus every such correspondence
has distortion at least \(2r\). The inclusion of the balls now gives
\(r\le\dgh(V,W)\le s\).
\end{proof}

\begin{prop}\label{pr:diam}
If \(U\) is bounded, then
\begin{equation}\label{eq:maxdiam}
 \max_{Z\in\B_r(U)}\diam Z=\diam U+2r.
\end{equation}
In particular, all centres of this ball are bounded and have the same diameter.
\end{prop}
\begin{proof}
For every \(R\in\Rels(U,Z)\) we have \(\diam Z\le\diam U+\dis R\).
It follows from~\eqref{eq:gh} that every \(Z\in\B_r(U)\) is bounded.
Interchanging \(U\) and \(Z\) yields, for bounded spaces,
\begin{equation}\label{eq:diam}
 |\diam U-\diam Z|\le 2\dgh(U,Z).
\end{equation}
This proves the upper bound in~\eqref{eq:maxdiam}.
If \(D=\diam U>0\), multiplying the metric on \(U\) by \(1+2r/D\)
gives a space of diameter \(D+2r\), and the identity correspondence has
distortion \(2r\). If \(D=0<r\), a two-point space of diameter \(2r\)
attains the bound. If \(D=r=0\), take \(Z=U\).
For two centres of the same ball, apply Proposition~\ref{pr:radius}
and compare the right-hand sides of~\eqref{eq:maxdiam}.
\end{proof}

\subsection{Monotonicity in the radius}\label{ss:mono}

\begin{lemma}\label{lm:mono}
For all \(U,Z\in\GH\),
\begin{equation}\label{eq:dist}
 \dist(Z,\B_r(U)):=\inf_{W\in\B_r(U)}\dgh(Z,W)
     =(\dgh(U,Z)-r)_+,
\end{equation}
where \(t_+=\max\{t,0\}\). In particular, for \(s\ge r\),
\[
 \B_r(U)\subseteq\B_r(V)\ \Longrightarrow\
 \B_s(U)\subseteq\B_s(V),\qquad \Cen_r(U)\subseteq\Cen_s(U).
\]
\end{lemma}
\begin{proof}
Put \(D=\dgh(U,Z)\). The triangle inequality gives the lower bound
in~\eqref{eq:dist} and proves equality when \(D=\infty\).
If \(D\le r\), take \(W=Z\). If \(r=0\), take \(W=U\).

Suppose \(0<r<D<\infty\). We interpolate the metrics on a correspondence
as in~\cite[Theorem~4]{bit}. For \(\eps>0\), choose \(R\in\Rels(U,Z)\)
such that \(D\le L=\frac12\dis R<D+\eps\). Set \(t=r/L\)
and equip \(R\) with the metric
\[
 d_t\bigl((u,z),(u',z')\bigr)=(1-t)d_U(u,u')+t\,d_Z(z,z').
\]
Since \(0<t<1\), this expression vanishes only when both coordinates
agree. The triangle inequality follows from those for \(d_U\) and \(d_Z\).
For \(W=(R,d_t)\), the graphs of the projections onto \(U\) and \(Z\)
have distortions at most \(2tL\) and \(2(1-t)L\), respectively. Hence
\[
 \dgh(U,W)\le tL=r,\qquad
 \dgh(W,Z)\le (1-t)L=L-r<D-r+\eps .
\]
The choice \(t=r/L\) ensures that \(W\) lies in the closed ball
for every \(\eps\). Letting \(\eps\) tend to zero proves~\eqref{eq:dist}.

For \(s\ge r\) the formula gives
\[
  \B_s(U)=\{Z\in\GH\mid\dist(Z,\B_r(U))\le s-r\}.
\]
The infimum cannot increase when we enlarge the class over which
it is taken. This proves the assertion about inclusions. Applying it
in both directions proves monotonicity of the classes in~\eqref{eq:centres}.
\end{proof}

\subsection{A one-sided estimate for correspondences}\label{ss:order}

We write \(X\pre Y\) if for every \(\eps>0\) there exists
\(R\in\Rels(X,Y)\) such that
\begin{equation}\label{eq:order}
  d_X(x,x')\le d_Y(y,y')+\eps
  \quad\text{for all }(x,y),(x',y')\in R.
\end{equation}
This relation is reflexive and transitive, since the errors
in~\eqref{eq:order} add under composition of correspondences.
If \(f\colon Y\to X\) is a nonexpansive surjection, the pairs
\((f(y),y)\) give a correspondence satisfying~\eqref{eq:order}
with zero error.

The relation \(X\pre Y\) holds if and only if for every \(\eps>0\)
there is a map \(f\colon Y\to X\) satisfying
\begin{equation}\label{eq:maps}
 d_X(f(y),f(y'))\le d_Y(y,y')+\eps,\qquad
 \dist(x,f(Y))\le\eps\quad (x\in X).
\end{equation}
Indeed, given \(R\) as in~\eqref{eq:order}, choose one partner \(f(y)\)
for each \(y\in Y\). The first inequality follows immediately.
If \((x,y)\in R\), applying~\eqref{eq:order} to two pairs with the same
second coordinate gives \(d_X(x,f(y))\le\eps\).
Conversely, choose \(f\) satisfying~\eqref{eq:maps} with error \(\eps/4\).
The pairs \((x,y)\) for which \(d_X(x,f(y))<\eps/3\) form a correspondence,
and the error in~\eqref{eq:order} is at most \(2\eps/3+\eps/4<\eps\). For compact spaces, the fixed-error version of~\eqref{eq:maps} appears
in~\cite[Definition~31 in the arXiv version]{ky}.
\begin{lemma}[Comparison of balls]\label{lm:incl}
For all \(X,Y\in\GH\),
\begin{equation}\label{eq:necessity}
   \B_r(X)\subseteq\B_r(Y)\ \Longrightarrow\ X\pre Y.
\end{equation}
If \(\diam Y\le 2r\), the converse also holds.
\end{lemma}
\begin{proof}
Fix \(r\). For each \(\eps>0\), modify the metric of \(X\) by setting
\begin{equation}\label{eq:metric}
 \varphi_\eps(t)=t+2r\min\{t/\eps,1\},\qquad
 X_\eps=(X,\varphi_\eps\circ d_X).
\end{equation}
The function \(\varphi_\eps\) is increasing and subadditive, and vanishes
only at zero. Hence \(X_\eps\) is a metric space. The identity
correspondence has distortion at most \(2r\), so the inclusion of balls
gives \(X_\eps\in\B_r(Y)\).

Choose \(R_\eps\in\Rels(X_\eps,Y)\) with \(\dis R_\eps<2r+\eps\).
View it as a relation between the original sets \(X\) and \(Y\).
For any \((x,y),(x',y')\in R_\eps\) with \(d_X(x,x')\ge\eps\), we have
\[
 d_X(x,x')+2r=d_{X_\eps}(x,x')<d_Y(y,y')+2r+\eps .
\]
Cancelling \(2r\) gives~\eqref{eq:order}. If \(d_X(x,x')<\eps\),
the estimate holds automatically. This proves~\eqref{eq:necessity}.

Now suppose \(X\pre Y\), \(\diam Y\le 2r\), and \(Z\in\B_r(X)\).
Choose \(R\in\Rels(X,Y)\) satisfying~\eqref{eq:order} and
\(S\in\Rels(X,Z)\) of distortion less than \(2r+\eps\). Set
\[
 T=\{(y,z)\mid\text{there exists }x\in X
                \text{ with }(x,y)\in R,\ (x,z)\in S\}.
\]
Both projections of \(T\) are surjective because \(R\) and \(S\)
are correspondences. Given two pairs \((y,z),(y',z')\in T\), choose
intermediate points \(x,x'\), respectively. Then
\begin{align*}
 d_Z(z,z')&\le d_X(x,x')+2r+\eps\le d_Y(y,y')+2r+2\eps,\\
 d_Y(y,y')&\le\diam Y\le 2r\le d_Z(z,z')+2r .
\end{align*}
Thus \(\dis T\le 2r+2\eps\). Since \(\eps>0\) was arbitrary,
\(Z\in\B_r(Y)\).
\end{proof}

\begin{remark}
The diameter bound in the converse of Lemma~\ref{lm:incl} can be
weakened. It suffices that, for every \(\eps>0\), the correspondence
in~\eqref{eq:order} can be chosen to satisfy the additional condition
\begin{equation}\label{eq:large}
  d_Y(y,y')>2r\ \Longrightarrow\ d_Y(y,y')\le d_X(x,x')+\eps .
\end{equation}
Only for these pairs does the second estimate in the proof need to change.
For them, \(d_Y(y,y')\le d_X(x,x')+\eps\le d_Z(z,z')+2r+2\eps\).
If \(2r\ge\diam Y\), there are no such pairs and~\eqref{eq:order}
alone suffices.
\end{remark}

\begin{theorem}[Stabilization]\label{th:stable}
Let \(X\) be bounded and put \(D=\diam X\). For every \(r\ge D/2\),
\begin{equation}\label{eq:stability}
 \Cen_r(X)=\Cen_{D/2}(X)
          =\{Y\in\GH\mid X\pre Y,\ Y\pre X\}.
\end{equation}
In particular, two bounded spaces \(X,Y\) determine the same ball
at some radius if and only if \(X\pre Y\) and \(Y\pre X\).
\end{theorem}
\begin{proof}
Equality of the balls implies both relations by Lemma~\ref{lm:incl}.
Conversely, \(Y\pre X\) implies \(\diam Y\le D+\eps\) for every
\(\eps>0\), since the correspondence in~\eqref{eq:order} covers all
points of \(Y\). The reverse comparison using \(X\pre Y\) yields
\(\diam Y=D\). For \(2r\ge D\), the converse in Lemma~\ref{lm:incl}
therefore applies in both directions.
\end{proof}

For fixed \(X,Y\), the set of radii at which their balls coincide is
either empty or a closed ray \([\rho,\infty)\). Indeed, this set is
upward closed by Lemma~\ref{lm:mono}, and whenever \(r_n\downarrow\rho\),
we have \(\B_\rho(X)=\bigcap_n\B_{r_n}(X)\), with the same identity for
\(Y\). In particular, the balls coincide at arbitrarily small positive
radii if and only if \(\dgh(X,Y)=0\).

\subsection{Density and the number of centres}\label{ss:density}

The \emph{density} \(\dens X\) of \(X\) is the least cardinality of a dense
subset of \(X\). A \(\delta\)-net is a subset whose open \(\delta\)-balls
cover the entire space.

\begin{lemma}[Transfer of nets]\label{lm:net}
Suppose \(X\pre Y\). If \(Y\) has a \(\delta\)-net of cardinality
\(\lambda\), then \(X\) has a \(2\delta\)-net of cardinality at most
\(\lambda\).
\end{lemma}
\begin{proof}
Let \(A\subseteq Y\) be such a net. Choose \(R\) as in~\eqref{eq:order}
with \(\eps=\delta\). For each \(v\in A\), fix \(x_v\) with \((x_v,v)\in R\).
Given \(x\in X\), choose \(y\in Y\) and then \(v\in A\) such that
\((x,y)\in R\) and \(d_Y(y,v)<\delta\).
Then \(d_X(x,x_v)\le d_Y(y,v)+\delta<2\delta\).
\end{proof}

\begin{theorem}\label{th:density}
Let \(X\) have infinite density \(\kappa\). For every \(r\), each
\(Y\in\Cen_r(X)\) has density \(\kappa\), and
\begin{equation}\label{eq:card}
                  |\Cent_r(X)|\le 2^\kappa .
\end{equation}
The space \(X\) may be unbounded.
\end{theorem}
\begin{proof}
Lemma~\ref{lm:incl} gives \(Y\pre X\) and \(X\pre Y\).
A dense subset of \(X\) of cardinality \(\kappa\) is a \(1/(2n)\)-net
for every \(n\ge1\). By Lemma~\ref{lm:net}, \(Y\) admits \(1/n\)-nets
of cardinality at most \(\kappa\). Their union is dense in \(Y\) and
has cardinality at most \(\aleph_0\cdot\kappa=\kappa\).

If \(Y\) had finite density, it would be finite. Writing \(|Y|=m\),
we could transfer nets in the other direction and cover \(X\) by
\(m\) balls of arbitrarily small radius. This is impossible. Among
any \(m+1\) distinct points of \(X\), the minimum pairwise distance is
positive, and a ball of radius less than half this minimum contains
at most one of the chosen points. Thus \(\dens Y\) is infinite, and we
can interchange the roles of the spaces to get \(\dens X\le\dens Y\).

For any \(Y\in\Cen_r(X)\), take a dense subspace \(A\subseteq Y\) of
cardinality \(\kappa\). Since \(\dgh(A,Y)=0\), it represents the same
class of centres as \(Y\). We can transport its metric to a fixed set
\(I\) of cardinality \(\kappa\). The number of real-valued functions on
\(I\times I\) is
\[
 |\mathbb R|^{\kappa\cdot\kappa}
      =(2^{\aleph_0})^\kappa=2^\kappa .
\]
The metrics on \(I\) that yield the given ball thus represent every
class in \(\Cent_r(X)\). This proves~\eqref{eq:card}.
\end{proof}

For finite \(X\), transferring finite nets in both directions gives
\(|Y|=|X|\). When \(\dens X=\kappa\) is infinite, the cardinality of \(Y\)
itself is at most \(2^\kappa\), since every point is determined by its
distances to the points of a dense subset of cardinality \(\kappa\).
Thus the centres of any fixed ball also admit a set of representatives
up to isometry.

Borisova proved that metric spaces at zero Gromov–Hausdorff distance have equal density \cite{borisova}. Theorem 2 generalizes this assertion to arbitrary centers of a single ball whose mutual distance may be positive.

\section{Balls with a compact centre}\label{sec:compact}

\begin{theorem}\label{th:compact}
Let \(X,Y\) be compact. If \(\B_r(X)=\B_s(Y)\), then \(r=s\)
and \(X\cong Y\).
\end{theorem}

We deform the metric of \(X\) to obtain compact spaces lying on both
spheres of the common radius about \(X\) and \(Y\). Passing to the limit
in correspondences between these spaces and \(Y\) yields a nonexpansive
surjection from \(Y\) onto \(X\).

\begin{proof}
By Propositions~\ref{pr:radius} and~\ref{pr:diam}, we have
\(r=s\) and \(\diam X=\diam Y=D\). If \(D=0\), both spaces are singletons.
Suppose \(D>0\).

\smallskip
\noindent\emph{Points on both spheres.}
For \(0<\eps<D\), consider \(X_\eps\) from~\eqref{eq:metric}.
The inequalities
\[
 t\le\varphi_\eps(t)\le(1+2r/\eps)t
\]
show that \(X_\eps\) is compact. A pair of points realizing
the diameter of \(X\) is at distance \(D+2r\) in \(X_\eps\).
This is the diameter of \(X_\eps\). Since
\(X_\eps\in\B_r(X)=\B_r(Y)\), inequality~\eqref{eq:diam} gives
\begin{equation}\label{eq:sphere}
             \dgh(X,X_\eps)=\dgh(Y,X_\eps)=r .
\end{equation}

\smallskip
\noindent\emph{The limiting correspondence.}
Put \(\eps_n=D/(n+1)\) for \(n\ge1\).
By~\eqref{eq:sphere} there are correspondences
\(R_n\in\Rels(X_{\eps_n},Y)\) with \(\dis R_n<2r+\eps_n\).
As in the proof of Lemma~\ref{lm:incl}, we regard the same pairs as
points of \(X\times Y\) with the original metrics and obtain
\begin{equation}\label{eq:compact}
 d_X(x,x')\le d_Y(y,y')+\eps_n
       \quad\bigl((x,y),(x',y')\in R_n\bigr).
\end{equation}
Replace each \(R_n\) by its closure in \(X\times Y\). The projections
remain surjective, and~\eqref{eq:compact} holds on the closure by
continuity of both metrics.

The set of closed correspondences between two compact spaces is compact
in the Hausdorff metric induced by the maximum metric on \(X\times Y\)
\cite[Proposition~2.3]{iit}. Passing to a subsequence, we may therefore
assume that \(R_n\) converges to a closed correspondence \(R\).
For any two pairs in \(R\), Hausdorff convergence allows us to approximate
both by pairs in \(R_n\) for each \(n\). Passing to the limit
in~\eqref{eq:compact} yields
\[
  d_X(x,x')\le d_Y(y,y')\qquad ((x,y),(x',y')\in R).
\]
Taking \(y=y'\) gives \(x=x'\). Every \(y\in Y\) therefore has a unique
partner \(f(y)\in X\). Since both projections of \(R\) are surjective,
\(f\colon Y\to X\) is a nonexpansive surjection. 
\smallskip
\noindent\emph{The isometry.}
Interchanging \(X\) and \(Y\) gives a nonexpansive surjection
\(g\colon X\to Y\). By the Freudenthal--Hurewicz theorem~\cite{fh},
the nonexpansive surjection \(g\circ f\) of the compact space \(Y\)
onto itself is an isometry. Hence
\[
 d_Y(y,y')=d_Y(gf(y),gf(y'))\le d_X(f(y),f(y'))\le d_Y(y,y').
\]
The surjection \(f\) preserves all distances, so \(X\cong Y\).
\end{proof}

\begin{samepage}
\begin{cor}\label{co:dense}
Let \(K\) be compact and \(\widehat Y\) the completion of \(Y\in\GH\).
The following are equivalent.
\begin{enumerate}
\item[\textup{(i)}] \(\B_r(K)=\B_s(Y)\).
\item[\textup{(ii)}] \(r=s\) and \(\widehat Y\cong K\).
\item[\textup{(iii)}] \(r=s\) and \(Y\) is isometric to a dense subspace of \(K\).
\end{enumerate}
\end{cor}
\end{samepage}
\begin{proof}
Assume \textup{(i)}. Proposition~\ref{pr:radius} gives \(s=r\).
The inclusion \(\B_r(Y)\subseteq\B_r(K)\) implies \(Y\pre K\).
Since \(K\) has finite nets of arbitrarily small radius,
Lemma~\ref{lm:net} gives such nets in \(Y\) as well.
Hence \(Y\) is totally bounded and its completion is compact.
As \(Y\) is dense in \(\widehat Y\), we have
\(\B_r(\widehat Y)=\B_r(Y)=\B_r(K)\).
Theorem~\ref{th:compact} now yields \(\widehat Y\cong K\), proving
\textup{(ii)}.

Restricting a surjective isometry \(\widehat Y\to K\) to \(Y\)
gives \textup{(iii)}. Finally, under \textup{(iii)}, density of the image
implies \(\dgh(Y,K)=0\), and \textup{(i)} follows.
\end{proof}

\begin{cor}\label{co:complete}
A ball with a compact centre has a unique complete centre up to isometry.
All its centres belong to a single class under \(\sim_0\).
\end{cor}
\begin{proof}
A complete subspace is closed, so a complete dense subspace of \(K\)
is all of \(K\). The second assertion follows from
Corollary~\ref{co:dense}\textup{(iii)}.
\end{proof}

For instance, \([0,1]\) and \(\mathbb Q\cap[0,1]\) are nonisometric
spaces at zero Gromov--Hausdorff distance. They determine the same
balls at every radius.

\section{The infinite simplex}\label{sec:simplex}

Let \(\kappa\) be an infinite cardinal and \(a>0\).
The \emph{simplex} \(E_\kappa(a)\) is the equilateral metric space of
cardinality \(\kappa\) in which the distance between any two distinct
points is \(a\). For a metric space \(Y\) with \(|Y|\ge\kappa\), let
\(\mathcal D_\kappa(Y)\) denote the set of all partitions of \(Y\) into
\(\kappa\) nonempty parts. Following~\cite{git}, put
\begin{equation}\label{eq:alpha}
 \alpha_\kappa(Y)=\sup_{\mathcal D\in\mathcal D_\kappa(Y)}
 \inf_{\substack{A,B\in\mathcal D\\A\ne B}}d(A,B),\qquad
 d(A,B)=\inf_{u\in A,\,v\in B}d_Y(u,v).
\end{equation}
Only distances between distinct parts enter the inner infimum.
For convenience, put \(\alpha_\kappa(Y)=0\) when \(|Y|<\kappa\).

\begin{theorem}\label{th:simplex}
Let \(E=E_\kappa(a)\). Then
\begin{equation}\label{eq:simplex}
 |\Cent_r(E)|=
 \begin{cases}
  1,&0\le r<a/2,\\
  2^\kappa,&a/2\le r<\infty .
 \end{cases}
\end{equation}
For \(r<a/2\), every centre is isometric to \(E\).
For \(r\ge a/2\), a space \(Y\) is a centre of \(\B_r(E)\)
if and only if
\begin{equation}\label{eq:criterion}
       \diam Y=a,\qquad \dens Y=\kappa,\qquad \alpha_\kappa(Y)=a .
\end{equation}
In the latter case there are \(2^\kappa\) complete centres at pairwise
Gromov--Hausdorff distance \(a/4\).
\end{theorem}

\subsection{Short distances at small radii}\label{ss:small}

We call \(X\) \emph{\(a\)-separated} if the distance between any two
distinct points of \(X\) is at least \(a\). The next lemma applies to
every such space.

\begin{lemma}\label{lm:separation}
Suppose \(X\) is \(a\)-separated and \(r<a/2\).
Then every \(Y\in\Cen_r(X)\) is \(a\)-separated and \(|Y|=|X|\).
\end{lemma}
\begin{proof}
We first claim that any \(W\) containing an isometric copy of
\([0,a]\) satisfies
\begin{equation}\label{eq:interval}
                         \dgh(X,W)\ge a/2.
\end{equation}
If a correspondence had distortion \(\delta<a\), any two partners of
the same \(w\in W\) would be at distance at most \(\delta\) in \(X\),
hence equal. This gives a surjection \(\pi\colon W\to X\).
If \(d_W(w,w')<a-\delta\), then \(d_X(\pi(w),\pi(w'))<a\), so
\(\pi(w)=\pi(w')\). Thus \(\pi\) is locally constant and therefore
constant on the connected interval. Its endpoints give distortion
at least \(a\), a contradiction.

Now suppose \(p,q\in Y\) satisfy \(0<b=d_Y(p,q)<a\).
We replace this pair by an interval of length \(a\) to obtain a space \(W\)
with \(\dgh(Y,W)<a/2\). Put
\[
 A=Y\setminus\{p,q\},\qquad I=[0,a],\qquad W=A\sqcup I .
\]
Keep the original metrics on \(A\) and \(I\). For \(x\in A\) and
\(t\in I\), define the cross-distances by
\[
 d_W(x,t)=h(x):=\max\{a/2,d_Y(x,p),d_Y(x,q)\}.
\]
The function \(h\) is nonexpansive, being the maximum of three
nonexpansive functions. Moreover,
\[
 |h(x)-h(x')|\le d_Y(x,x')\le h(x)+h(x'),\qquad |t-t'|\le a\le2h(x).
\]
The upper bound on \(d_Y(x,x')\) follows by using \(p\) as an intermediate
point. The first pair of inequalities handles triangles with two vertices
in \(A\), and the last inequality handles those with two vertices in \(I\).
Thus \(d_W\) is a metric.

Match each point of \(A\) with its copy, match \(p\) with the entire
half-interval \([0,a/2]\), and match \(q\) with \([a/2,a]\).
This gives a correspondence \(R\) between \(Y\) and \(W\).
Distances within \(A\) are unchanged. Each half-interval has diameter
\(a/2\). For partners in opposite halves the error is at most
\(\max\{b,a-b\}\), since we compare \(b\) with a number in \([0,a]\).
For a mixed pair \(x\in A\), \(u\in\{p,q\}\), we have
\[
  0\le h(x)-d_Y(x,u)\le\max\{a/2,b\}.
\]
Here we used the definition of \(h\) and
\(|d_Y(x,p)-d_Y(x,q)|\le b\). Together with~\eqref{eq:interval}
these estimates give
\[
 \dis R\le\max\{a/2,b,a-b\}<a,\qquad
 \dgh(Y,W)<a/2\le\dgh(X,W).
\]

Set \(\rho=\max\{r,\dgh(Y,W)\}\). Then \(r\le\rho<a/2\) and
\(W\in\B_\rho(Y)\setminus\B_\rho(X)\), contrary to Lemma~\ref{lm:mono}.
Thus \(Y\) is \(a\)-separated. Finally, \(\dgh(X,Y)\le r<a/2\), so there
is a correspondence between \(X\) and \(Y\) of distortion less than \(a\).
Since both spaces are \(a\)-separated, this is the graph of a bijection.
\end{proof}

\begin{proof}[Proof of Theorem~\ref{th:simplex} for \(r<a/2\)]
If \(Y\in\Cen_r(E)\), then \(\diam Y=a\) by Proposition~\ref{pr:diam}.
By Lemma~\ref{lm:separation}, all nonzero distances in \(Y\) are at least
\(a\) and \(|Y|=\kappa\). Hence all these distances equal \(a\), and any
bijection \(Y\to E\) is an isometry.
\end{proof}

\subsection{All centres at and above the threshold}\label{ss:partition}

\begin{proof}[Proof of the criterion~\eqref{eq:criterion}]
Let \(r\ge a/2\). By Theorem~\ref{th:stable}, it is necessary and
sufficient that \(E\pre Y\) and \(Y\pre E\).

Suppose \(Y\in\Cen_r(E)\). Proposition~\ref{pr:diam} and
Theorem~\ref{th:density} give \(\diam Y=a\) and \(\dens Y=\kappa\).
Fix \(0<\eps<a\). In a correspondence \(R\in\Rels(E,Y)\) satisfying
\eqref{eq:order} for \(E\pre Y\), every point of \(Y\) has a unique
partner in \(E\). Indeed, two partners of the same point would be at
distance at most \(\eps<a\). The resulting surjection
\(\pi\colon Y\to E\) partitions \(Y\) into \(\kappa\) nonempty fibres.
For \(y,y'\) in distinct fibres,
\[
  a=d_E(\pi(y),\pi(y'))\le d_Y(y,y')+\eps .
\]
Thus \(\alpha_\kappa(Y)\ge a-\eps\). Since \(\eps\) can be arbitrarily
small and \(\alpha_\kappa(Y)\le\diam Y=a\), we have
\(\alpha_\kappa(Y)=a\).

Conversely, suppose~\eqref{eq:criterion} holds. For every \(\eps>0\)
there is a partition of \(Y\) into \(\kappa\) parts whose pairwise
distances are at least \(a-\eps\). Index the parts by the points of \(E\).
Assigning to each point of \(Y\) the index of its part gives \(E\pre Y\).

To prove \(Y\pre E\), choose a dense subset \(\{y_e\mid e\in E\}\)
of \(Y\) of cardinality \(\kappa\). Put
\[
 R=\{(y,e)\in Y\times E\mid d_Y(y,y_e)<\eps/2\}.
\]
Both projections are surjective. For \((y,e),(y',e')\in R\) with \(e=e'\)
we have \(d_Y(y,y')<\eps\). If \(e\ne e'\), then
\(d_Y(y,y')\le a=d_E(e,e')\). In either case~\eqref{eq:order} holds.
\end{proof}

\begin{example}[The supremum need not be attained]\label{ex:sup}
Let \(|J|=\kappa\) and \(Y=J\times\{1,2,\ldots\}\).
For distinct \(y=(i,n)\) and \(y'=(j,m)\), put
\[
 d_Y(y,y')=a\left(1-\frac{1}{1+\max\{n,m\}}\right).
\]
All nonzero distances belong to \([a/2,a)\), so the triangle inequality
holds. The space is complete, \(\dens Y=\kappa\), and \(\diam Y=a\).
Combine the first \(N\) levels into one part and put each remaining
point in a singleton part. This gives \(\kappa\) parts at pairwise
distances at least \(a(1-1/(N+2))\). Hence \(\alpha_\kappa(Y)=a\).
Yet no two points of \(Y\) are at distance \(a\). Consequently, the
supremum in~\eqref{eq:alpha} is not attained, and every nonexpansive
map \(Y\to E\) is constant. Nevertheless,
\(\B_r(Y)=\B_r(E)\) for every \(r\ge a/2\).
\end{example}

\subsection{A family of pairwise separated centres}\label{ss:trees}

\begin{proof}[Completion of the proof of Theorem~\ref{th:simplex}]
By a result of Galvin, Hesse and Steffens~\cite[Lemma~5, p.~165]{ghs},
for every infinite cardinal \(\kappa\) there are \(2^\kappa\) pairwise
nonisomorphic trees on \(\kappa\) vertices. For each such tree \(T\)
with vertex set \(V(T)\), let \(Y_T=E\sqcup V(T)\). For distinct points
\(u,v\) define
\begin{equation}\label{eq:trees}
 d_{Y_T}(u,v)=
 \begin{cases}
  a/2,& u,v\in V(T)\text{ are adjacent in }T,\\
  a,&\text{otherwise}.
 \end{cases}
\end{equation}
The triangle inequality follows from \(a/2+a/2=a\).
The space is complete because it is \(a/2\)-separated.
Its cardinality and density are both \(\kappa\), and its diameter is \(a\).
The partition consisting of \(V(T)\) and the singletons \(\{e\}\),
\(e\in E\), has \(\kappa\) parts at pairwise distance \(a\).
By~\eqref{eq:criterion}, every \(Y_T\) is a centre for \(r\ge a/2\).

Let \(T,T'\) be nonisomorphic. Any bijection \(Y_T\to Y_{T'}\) has
distortion at most \(a/2\). On the other hand, a correspondence of
distortion strictly less than \(a/2\) would preserve all distances,
since distinct elements of \(\{0,a/2,a\}\) differ by at least \(a/2\).
Preservation of zero distance in both directions would make it the
graph of a bijective isometry. Joining pairs at distance \(a/2\) by
edges would then yield an isomorphism of the two trees. Indeed, the
points of \(E\) are isolated in this graph, and its only component
containing an edge is the original tree. This contradiction proves that
\begin{equation}\label{eq:tree-distance}
                     \dgh(Y_T,Y_{T'})=a/4 .
\end{equation}
There are therefore at least \(2^\kappa\) classes of centres.
The reverse bound follows from Theorem~\ref{th:density} because
\(\dens E=\kappa\). This proves~\eqref{eq:simplex}.
\end{proof}

When \(\kappa=\aleph_0\), the number of classes of centres at \(r=a/2\)
is the cardinality of the continuum. In general, Theorem~\ref{th:simplex} shows both
that the factor \(1/2\) in~\eqref{eq:stability} cannot be decreased
and that equality can hold in~\eqref{eq:card}.

\section{Prescribing the threshold for loss of uniqueness}\label{sec:threshold}

For a simplex, the threshold for loss of uniqueness is half its side
length, and the side length equals the diameter. To vary the diameter
while keeping the threshold fixed, we adjoin one point to the simplex.
Given \(0<D<\infty\) and a nonempty space \(Z\) with \(\diam Z<D\),
let \(Z^D\) denote the space obtained by adjoining one point at distance
\(D\) from every point of \(Z\).

\begin{theorem}\label{th:prescribed}
Let \(\kappa\) be an infinite cardinal, \(D>0\), and \(0<t\le D/2\).
There exists a complete metric space \(X\) of diameter
\(D\) and density \(\kappa\) with the following properties.
If \(r<t\), every centre of \(\B_r(X)\) is isometric to \(X\).
If \(r\ge t\), then
\[
 \Cen_r(X)=\Cen_t(X), \qquad |\Cent_r(X)|=2^\kappa .
\]
This class contains \(2^\kappa\) complete centres at pairwise
Gromov--Hausdorff distance \(t/2\).
\end{theorem}

\begin{proof}
Put \(a=2t\) and \(E=E_\kappa(a)\).
If \(a=D\), take \(X=E\) and apply Theorems~\ref{th:stable}
and~\ref{th:simplex}. Suppose henceforth that \(a<D\).
Take \(X=E^D\) and denote the extra point by \(o\).
The two nonzero distances in \(X\) are \(a\) and \(D\).
In particular, \(X\) is \(a\)-separated, hence complete, and
\(\dens X=|X|=\kappa\). By construction, \(\diam X=D\).

\smallskip
\noindent\emph{The form of an arbitrary centre.}
We show that for every \(r\), each \(Y\in\Cen_r(X)\) is isometric to
some \(Z^D\) with \(Z\in\Cen_{a/2}(E)\).
Lemma~\ref{lm:incl} gives \(X\pre Y\) and \(Y\pre X\). Fix
\[
 0<\eps<\min\{a/2,(D-a)/2\},\qquad c=(D+a)/2 .
\]
Since \(X\) is \(a\)-separated, a correspondence witnessing \(X\pre Y\)
with error \(\eps\) defines a surjection \(g\colon Y\to X\).
Indeed, two partners of a single point of \(Y\) would be at distance
at most \(\eps<a\). Partition \(Y\) into the two nonempty sets
\[
 P=g^{-1}(\{o\}),\qquad Q=g^{-1}(E).
\]
For \(u\in P\) and \(v\in Q\), we have \(d_Y(u,v)\ge D-\eps>c\).
Also, \(\diam Q\ge a-\eps\) because \(g(Q)=E\).

Now choose \(S\in\Rels(Y,X)\) witnessing \(Y\pre X\) with the same
error. Put
\[
 A=\{y\mid (y,o)\in S\},\qquad
 B=\{y\mid (y,e)\in S\text{ for some }e\in E\}.
\]
Then \(A\cup B=Y\), \(\diam A\le\eps\), and \(\diam B\le a+\eps<c\).
Neither \(A\) nor \(B\) can meet both \(P\) and \(Q\), since the latter
two sets are at distance greater than \(c\). As \(A,B\) cover \(Y\),
they coincide with \(P,Q\) up to permutation.
The inequality \(\diam Q\ge a-\eps>\eps\) forces \(A=P\) and \(B=Q\).

Thus two points of \(Y\) belong to the same part if and only if their
distance is less than \(c\). Of the two parts, only \(P\) has diameter
less than \(a/2\). This describes \(P,Q\) independently of \(\eps\)
and of the chosen correspondences. We can therefore let \(\eps\)
tend to zero to obtain
\[
 \diam P=0,\qquad \diam Q=a,\qquad
 d_Y(u,v)=D\quad (u\in P,\ v\in Q),
\]
where the last equality also uses \(\diam Y=D\).
Thus \(P\) is a singleton and \(Y\cong Q^D\).
Restricting \(g\) to \(Q\) and \(S\) to \(Q\times E\) gives
\(E\pre Q\) and \(Q\pre E\), respectively, since the error can be made
arbitrarily small. Theorem~\ref{th:stable} now gives \(Q\in\Cen_{a/2}(E)\).

\smallskip
\noindent\emph{Uniqueness for \(r<a/2\).}
By Lemma~\ref{lm:separation}, \(Y\) is \(a\)-separated.
Since \(Q\) has diameter \(a\), all its nonzero distances equal \(a\).
By~\eqref{eq:criterion}, \(\dens Q=\kappa\). Hence \(Q\cong E\)
and \(Y\cong X\).

\smallskip
\noindent\emph{Sufficiency for \(r\ge a/2\).}
We claim that
\begin{equation}\label{eq:extension}
 \Cen_r(E^D)=\{Z^D\mid Z\in\Cen_{a/2}(E)\},
 \qquad r\ge a/2.
\end{equation}
We have already proved the inclusion from left to right. For the other
inclusion, we use~\eqref{eq:large} to handle distances to the extra points.

Let \(Z\in\Cen_{a/2}(E)\) and let \((U,V)\) be either \((E,Z)\)
or \((Z,E)\). Then \(U\pre V\) and \(\diam U=\diam V=a\).
For \(\eps>0\), extend a correspondence between \(U\) and \(V\)
satisfying~\eqref{eq:order} by pairing the two extra points.
The resulting \(R\in\Rels(U^D,V^D)\) still satisfies~\eqref{eq:order}.
If \((u,v),(u',v')\in R\) and \(d_{V^D}(v,v')>2r\), one of \(v,v'\)
must be the extra point, since \(\diam V=a\le2r\). In this case
\(d_{V^D}(v,v')=d_{U^D}(u,u')=D\). The remark following
Lemma~\ref{lm:incl} gives \(\B_r(U^D)\subseteq\B_r(V^D)\).
Taking both orders of \(U,V\) proves equality of the balls and
establishes~\eqref{eq:extension}. Its right-hand side is independent
of \(r\).

\smallskip
\noindent\emph{Counting centres.}
By~\eqref{eq:extension}, the spaces \(Y_T^D\) obtained from~\eqref{eq:trees}
are complete centres. Extending a bijection \(Y_T\to Y_{T'}\) to the
extra points gives distortion at most \(a/2\).
Any correspondence of distortion less than \(a/2\) would be the graph
of a bijection by \(a/2\)-separation. It would preserve pairs at distance
\(a/2\) in both directions, since all other nonzero distances are at least
\(a\). The extra point is isolated in the graph of these pairs, so the
tree can still be recovered. As in~\eqref{eq:tree-distance}, for
\(T\not\cong T'\) we obtain \(\dgh(Y_T^D,Y_{T'}^D)=a/4=t/2\).
Theorem~\ref{th:density} gives the upper bound.
\end{proof}

\end{document}